\documentclass[reqno]{amsart}
\usepackage{amsmath, amsthm, amsbsy, amsfonts, amssymb}
\usepackage{txfonts, euscript, mathrsfs, mathbbol} 
\usepackage{tabularx, booktabs, supertabular} 
\usepackage{mathtools} 
\usepackage{stackrel}
\usepackage{graphicx, amscd, tikz-cd, tikz} 
\usetikzlibrary[matrix, arrows, arrows.meta, calc, decorations.pathmorphing, backgrounds, positioning, fit, petri, cd]
\usepackage{setspace}
\newcommand{\Q}{\mathbb{Q}}  
\newcommand{\Z}{\mathbb{Z}}  

\newcommand{\abs}[1]{\lvert#1\rvert}

\newcommand{\op}[1]{\operatorname{#1}}
\newtheorem{theorem}{Theorem}
\newtheorem{lemma}[theorem]{Lemma}

\theoremstyle{definition}

\newtheorem{example}[theorem]{Example}

\theoremstyle{remark}
\newtheorem{remark}[theorem]{Remark}
\begin{document}
\title[Four quadratic forms whose cubes sum to zero]{Four quadratic forms whose cubes sum to zero}
\author{Tathagata Basak}
\address{Department of Mathematics\\Iowa State University, \\Ames, IA 50011}
\email{tathagat@iastate.edu}
\urladdr{http://orion.math.iastate.edu/tathagat}
\thanks{ Supported by
Simons Foundation Collaboration Grant 637005.}
%
%
%
%
%
%
%
\date{March 26, 2024}
\begin{abstract}
Let $u$ be an even integer not divisible by $3$.
For each $z =(z_1, z_2, z_3) \in \Z^3$ satisfying $z_2 \equiv 0 \bmod 2$ and 
$Q_u(z) = z_1^2 - z_2^2 - ((u^6 - 1)/3) z_3^2 = 0$,
 we find integral binary quadratic forms $s_z$, $t_z$  such that
 $s_z(x, y)^3 + t_z(x, y)^3 = s_z(y, x)^3 + t_z(y, x)^3$.
The coefficients of $s_z, t_z$ are integer linear combinations of $(z_1, z_2, z_3)$.
This yields a three parameter family of $4$-tuples of binary quadratic forms spanning
infinitely many $\op{GL}_2(\Z)$ orbits, whose 
cubes add up to zero. The first couple of examples go back to Ramanujan.
\end{abstract}
\maketitle
Given  $\alpha = (\alpha_0, \alpha_1, \alpha_2)$, let $q_{\alpha}( x, y)$ denote the binary quadratic form
\begin{equation*}
q_\alpha( x, y) = \alpha_{0} x^2 + \alpha_{1} x y + \alpha_{2} y^2
\end{equation*}
with discriminant $\op{disc}(q_{\alpha} ) = \alpha_1^2 - 4 \alpha_0 \alpha_2$.
The binary quadratic forms
$q = x^2 + y^2$, $r = x^2 - y^2$, $s  = 2 x y$ satisfy
$q^2 - r^2 - s^2 = 0$ and this allows one to parametrize
Pythagorean triples.
In similar vein, we look for integral binary quadratic forms $(q, r, s, t)$ satisfying the equation
\begin{equation}
q^3 + r^3 + s^3 + t^3 = 0.
\label{eq-general-four-cubes}
\end{equation}
We call a solution $(q, r, s, t)$ of  equation \eqref{eq-general-four-cubes} {\it primitive} if 
the coefficients of the  quadratic forms $q$, $r$, $s$, $t$
all together have gcd $1$.
We consider the usual (right) action of
$\op{GL}_2(\Z)$ 
on the set $\op{sym}^2((\Z^2)^{\vee})$  of integral binary quadratic forms,  
preserving the discriminant (see \cite{C})
corresponding to the symmetric square representation $\op{GL}_2(\Z) \to \op{GL}_3(\Z)$.
Explicitly the action is given by $(q, g) \mapsto q^g$ where
$q^g \bigl( \begin{smallmatrix} x \\ y \end{smallmatrix} \bigr) = 
q \bigl( g \bigl( \begin{smallmatrix} x \\ y \end{smallmatrix} \bigr) \bigr)$
for $  q \in  \op{sym}^2((\Z^2)^{\vee}))$ and $ g \in \op{GL}_2(\Z)$.
We let  $\lambda = \bigl( \begin{smallmatrix} 0 & 1 \\ 1 & 0 \end{smallmatrix} \bigr) \in \op{GL}_2(\Z)$.
\par
Parametrizing solutions of equation \eqref{eq-general-four-cubes} by homogeneous forms
have a long history. For example, see \cite{M} for four quartic forms whose
cubes add up to zero (\cite{M} refers back to \cite{D}).
Many  4-tuples of binary quadratic forms satisfying \eqref{eq-general-four-cubes} 
are known (see introduction of \cite{R} for a recent survey of what is known). This problem goes at-least back to  
Ramanujan \cite{Ra} who wrote down four such forms:
\begin{align*}
q(x, y) =   5 x^2 + 5  x y  - 3 y^2,  &&
r(x, y) =  -6 x^2 -  4  x y -  4 y^2, \\
s(x, y) =   3 x^2 -  5  x y -  5 y^2, &&
t(x, y) =   4 x^2 + 4  x y + 6 y^2.
\end{align*}
In this short note we find a new three parameter family  of solutions 
of equation \eqref{eq-general-four-cubes} or more precisely, of the equation
$q^3 + r^3 = (q^{\lambda})^3 + (r^{\lambda})^3$.
This family includes Ramanujan's example as the simplest case.
In particular, we prove the following theorem.
\begin{theorem}
\label{th-u24}
Let $u \in \Z$ be such that $u \equiv 2 $ or $4$ modulo $6$. Given $z = (z_1, z_2, z_3)$, let
\begin{equation*}
Q_u(z) :=  z_1^2 -  z_2^2  - v z_3^2 \text{\; where \;} v = (u^6 - 1)/3.
\end{equation*}
 Let $z  \in \Z^3$ be such that $z_2$ is even and such that $Q_u(z) = 0$. Let
\begin{equation*}
\alpha = \tfrac{u}{2}(  z_1 +  z_3,\;   2  z_2 ,\;   z_1 -  z_3)
\text{\; and \;}
\beta = \tfrac{1}{2}(z_2 + u^3 z_3, \;  2z_1, \; z_2  - u^3 z_3).
\end{equation*}
Then one has
\begin{equation}
 q_{\beta} ( x, y)^3 +   q_{-\alpha}(  x, y)^3    + q_{-\beta}(  y, x)^3 +   q_{\alpha}( y, x)^3= 0.
 \label{eq-sum-of-cubes-of-four-quadratic-forms}
\end{equation}
\end{theorem}
\begin{remark}
The integer points on the indefinite ternary quadratic from $Q_u(z) = 0$ are easily obtained by finding the set of 
rational points on the ellipse $x^2 +  v y^2 = 1$ which is just a $\mathbb{P}^1(\Q)$.
Parametrizing these rational points one obtains that the primitive integer solutions of $Q_u(z) = 0$,
up-to signs, all have the form
\begin{equation*}
(n^2 + v m^2, n^2 - v m^2, 2 m n)_* \text{\; for some  \;} m, n \in \Z,
\end{equation*}
where $(z_1, z_2, z_3)_*$ means $(z_1, z_2, z_3)/ \op{gcd}( z_1, z_2, z_3)$.
As $m, n, u$ varies, this yields a three parameter family of four tuples of quadratic forms
satisfying equation \eqref{eq-sum-of-cubes-of-four-quadratic-forms}.
This can be directly verified on the computer. However, we include a proof below because 
the proof may indicate way to obtain similar parametrizations in other Waring problems.
Infinitely many primitive 4-tuples $(q_*, r_*, s_*, t_*)$ can be obtained from the above by scaling and 
they contain infinitely many solutions that are inequivalent under the action of
$\op{GL}_2(\Z)$;  see remark \ref{r-GL2-orbits}.
\end{remark}
\begin{lemma} 
\label{l-sum-of-four-quadratic-forms-cubed}
Define the polynomials  $f_4, f_5, f_6 \in \Z[\alpha_0, \alpha_1, \alpha_2]$ by
\begin{equation*}
f_4(\alpha)= (\alpha_0 - \alpha_2) (\alpha_1^2 + \alpha_0 \alpha_2), \;\;\;\;
f_5(\alpha) = (\alpha_0^2 - \alpha_2^2) \alpha_1,\;\;\;\;
f_6(\alpha) = \alpha_0^3 - \alpha_2^3. 
\end{equation*}
Then
equation \eqref{eq-sum-of-cubes-of-four-quadratic-forms} holds
if and only if $f_j(\beta) = f_j(\alpha)$ for $j = 4, 5, 6$.
 \end{lemma}
\begin{proof} 
Verify that the expression in equation \eqref{eq-sum-of-cubes-of-four-quadratic-forms}  is equal to 
\begin{equation*}
(f_6(\beta) - f_6(\alpha ))  (x^6 - y^6) + 
 3 (f_5(\beta) - f_5(\alpha )) (x^5 y - x y^5) + 
 3(f_4(\beta) - f_4(\alpha )) (x^4 y^2- x^2 y^4).
\end{equation*}
\end{proof}
\begin{lemma}
\label{l-k}
Let $a_1, A_1, a_2, A_2 \in \Z$ such that
$a_1^3 - A_1^3 = a_2^3 - A_2^3$ and $a_i \neq \pm A_i$.
Write $\alpha = (a_1, b_1, A_1)$ and $\beta = (a_2, b_2, A_2)$.
Then equation \eqref{eq-sum-of-cubes-of-four-quadratic-forms}
holds if and only if
\begin{equation*}
b_i =  k/(a_i^2 - A_i^2)  \text{\; for \;} i = 1, 2, 
\text{\; where \;}  k \in \Z \text{\; and \;} k^2 = \prod_{i = 1}^2 (a_i + A_i)^2(a_i - A_i). 
\end{equation*}
In particular, equation \eqref{eq-sum-of-cubes-of-four-quadratic-forms} is satisfied
if and only if $\abs{(a_1 - A_1)(a_2 - A_2)}$ is a perfect square 
and $(a_i^2 - A_i^2)$ divides the integer $k$ given above.
\end{lemma}
\begin{proof}
The condition $a_1^3 - A_1^3 = a_2^3 - A_2^3$, 
says $f_6(\alpha) = f_6(\beta)$.
By lemma  \ref{l-sum-of-four-quadratic-forms-cubed}, 
equation \eqref{eq-sum-of-cubes-of-four-quadratic-forms} holds if and only if
$f_4(\alpha) = f_4(\beta)$ and 
$f_5(\alpha) = f_5(\beta)$. The equation $f_5(\alpha) = f_5(\beta)$ holds if and only if 
$b_i = k/(a_i^2 - A_i^2)$ for some $k \in \Z$.
Substituting this in the equation $f_4(\alpha) = f_4(\beta)$ and solving for $k^2$ one obtains
\begin{equation*}
k^2 
=  \frac{(a_1 - A_1) a_1 A_1 - (a_2 - A_2)  a_2 A_2 }{(a_1 - A_1)(a_1 + A_1)^2 - (a_2 - A_2) (a_2 + A_2)^2 }
\prod_{i = 1}^2 (a_i + A_i)^2 (a_i - A_i)
\end{equation*}
Since
$(a_i - A_i)  (a_i + A_i)^2
= (a_i^3 - A_i^3) + ( a_i - A_i)a_i A_i$ for $i = 1, 2$ and 
since $(a_1^3 - A_1^3 ) = (a_2^3 - A_2^3)$, 
it follows that the fraction appearing in the expression for $k^2$ is equal to $1$.
\end{proof}
Set $u^2 =  (a_2 - A_2)/(a_1 - A_1)$. Then 
the number $k$ appearing in Lemma \ref{l-k} satisfies
\begin{equation}
\pm k = (a_1^2 - A_1^2) (a_2 + A_2) u 
=  (a_1 + A_1) (a_2^2 - A_2^2)/u.
\label{eq-ku}
\end{equation}
Note that if $k \in \Z$, then $u \in \Q$.
We investigate solutions of \eqref{eq-sum-of-cubes-of-four-quadratic-forms}
when $u$ is an integer. Set 
\begin{equation*}
a_3 = (a_1 - A_1).
\end{equation*}
So  $ (a_2 - A_2) = u^2(a_1 - A_1) = u^2 a_3$.
Let $a = (a_1, a_2, a_3)$. Recall that $v = (u^6 - 1)/3$. Let
\begin{equation*}
Q^*_u(a) = 3 (a_1^2 -  u^2 a_2^2 - v a_3^2 -  a_1 a_3 +  u^4 a_2 a_3).
\end{equation*}
\begin{theorem} 
\label{th-u}
Let $u > 1 $ be a positive integer.
Let $a = (a_1, a_2, a_3) \in \Z^3$ such that $Q^*_u(a) =  0$ 
and $u \mid ( 2a_1 - a_3)$. 
Then equation \eqref{eq-sum-of-cubes-of-four-quadratic-forms} holds with
\begin{equation*}
(\alpha; \beta) 
 = ( a_1,  (2 a_2 - u^2 a_3)u, a_1 - a_3;  \; a_2, ( 2a_1 - a_3)/u,  a_2 - u^2 a_3).
\end{equation*}
\end{theorem}
\begin{proof}
Write $(\alpha; \beta) = (a_1, b_1, A_1; a_2, b_2, A_2)$ as in Lemma \ref{l-k} and use the notation
of that lemma.
Then we have $(a_2 - A_2) = u^2(a_1 - A_1)$.
So the equation $a_1^3 - A_1^3 = a_2^3 - A_2^3$ holds if and only if
\begin{equation*}
(a_1^2 + a_1 A_1 + A_1^2) = u^2(a_2^2 + a_2 A_2 + A_2^2).
\end{equation*}
This equation, written in terms of $(a_1, a_2, a_3)$ using 
$A_1 = a_1 - a_3$ and $A_2 = a_2 - u^2 a_3$, becomes
$Q^*_u(a) = 0$. So $Q^*_u(a) = 0$ implies $a_1^3 - A_1^3 = a_2^3 - A_2^3$.
As we have already noted, 
$(a_2 - A_2)/(a_1 - A_1) = u^2$ is a square of an integer implies
the number $k$ appearing in Lemma \ref{l-k} is an integer.
Note that $b_2 \in \Z$ since $u \mid (2 a_1 - a_3)$.
Now the theorem follows from Lemma \ref{l-k} in view of equation \eqref{eq-ku}.
\end{proof}
\begin{proof}[proof of Theorem \ref{th-u24}]
We specialize to $u = 2$ or $4 \bmod 6$ in Theorem \ref{th-u}.
Diagonalize the form $Q^*_u(a)$ by making the change of variables:
%
\begin{equation*}
z = (z_1, z_2, z_3)  = ((2a_1 - a_3)/u,\;  2 a_2 - u^2 a_3, \; a_3/u)  
\end{equation*}
and verify that  $Q^*_u(a) = (3 u^2/4) Q_u(z)$.
Observe that $a = (a_1, a_2, a_3)$ satisfies $a \in \Z^3$ and $u \mid (2 a_1 - a_3)$ and $Q^*_u(a) = 0$
if and only if $ (z_1, z_2/2, u z_3/2) \in \Z^3$ and $Q_u(z) = 0$.
Suppose $(z_1, z_2, z_3)$ are such that $(z_1, z_2/2, u z_3/2) \in \Z^3$ and $Q_u(z) = 0$. Then
\begin{equation*}
(u/2)^2 \mid (u/2)^2(z_1^2 - z_2^2) =  v (u z_3/2)^2.
\end{equation*}
Suppose $p $ is a prime factor of $u/2$. Then $p \neq 3$, so $p \nmid v$ and hence
 $\op{gcd}( u/2 , v) = 1$ and hence $u/2 \mid u z_3/2$ and in-fact $z_3 \in \Z$.
 It follows that $a = (a_1, a_2, a_3)$ satisfy the conditions of Theorem \ref{th-u}
if and only if $z\in \Z^3$ satisfies $Q_u(z) = 0$ and $2 \mid z_2$.
Now theorem \ref{th-u24} follows from Theorem \ref{th-u} by
writing $(\alpha; \beta)$ in terms of $(z_1, z_2, z_3)$.
\end{proof}
When $u = 2$, Theorem \ref{th-u24} takes the form below and many ``small solutions" are obtained.
%
\begin{theorem}
\label{th-when-u-is-2}
 Let $Q_2(z) = z_1^2 - z_2^2 - 21 z_3^2$.
Let $z = (z_1, z_2, z_3) \in \Z^3$ satisfy $Q_2(z) = 0$ and $2 \mid z_2$.
Then  equation \eqref{eq-sum-of-cubes-of-four-quadratic-forms} holds with
\begin{equation*}
\alpha = (z_1 + z_3,  2 z_2,  z_1 - z_3), \text{ \; and \;}
\beta = \tfrac{1}{2} (z_2 + 8 z_3, 2 z_1, z_2 - 8 z_3).
\end{equation*}
\end{theorem}
\begin{example}$\;$
\label{ex-examples}
The rows of the table below shows five small solutions with $u = 2$:

\medskip

\centerline{
\begin{tabular}{|ccc|ccc|ccc|} 
\hline
   &  $z$ & &  & $\alpha$ &  &  & $\beta$ &   \\
     \hline
     \hline
  5 &     2 &    1 &     6 &    4 &    4 &    5 &    5 &    -3 \\     
11 &   10  &   1 &   12 &  20 &  10 &    9 &  11 &     1 \\
17 &   10 &   3  &   20 &  20 &  14 &  17 &  17 &    -7 \\
23 &    2  &   5  &   28 &    4 &  18 &  21 &  23 &  -19 \\
38 &   10 &   8  &   46 &  20 &  30 &  37 &  38 &  -27 \\
\hline
\end{tabular}
}

\medskip

The smallest solution of $Q_2(z) = 0$ is $z = (5, 2,1)$ and this yields Ramanujan's solutions given
in the introduction. 
The second solution in the list,
$(\alpha; \beta) = (12, 20,  10;   9,  11,   1)$.  corresponds to Ramanujans taxicab observation
$1^3 + 12^3 = 10^3 + 9^3$, so must have been known to him.
Note that if $\alpha = (\alpha_0, \alpha_1, \alpha_2)$ and
 $\beta= (\beta_0, \beta_1, \beta_2)$ give a solution
to \eqref{eq-sum-of-cubes-of-four-quadratic-forms}, then so does $(\alpha_0, -\alpha_1, \alpha_2)$ and
$ (\beta_0, -\beta_1, \beta_2)$.
So without loss we may assume $\beta_1 > 0$.
\end{example}
\begin{remark}
\label{r-GL2-orbits}
Let $g \in \op{GL}_2(\Z)$.  Let   $(q, r, s, t) 
= ( q_{\beta}, q_{-\alpha} ,  q_{-\beta}^{\lambda},  q_{\alpha}^{\lambda} )$ be a solution 
of equation \eqref{eq-sum-of-cubes-of-four-quadratic-forms} obtained in Theorem \ref{th-u24}.
The forms $q$ and $q^g$ have the same discriminant and similarly 
$r$ and $r^g$ etc.
Using $Q_u(z) = z_1^2 - z_2^2 - v z_3^2 = 0$, one computes
\begin{equation*}
\op{disc}( q_{\alpha}) = u^2 (z_2^2 - z_1^2 + z_3^2) = u^2(1 - v)z_3^2 
\text{\; and \;}
\op{disc}( q_{\beta}) = (z_1^2 - z_2^2 + u^6 z_3^2) = (u^6 + v)z_3^2.
\end{equation*}
So for distinct values of $z_3$ (with $u = 2$)  or for distinct values of $u$ (with $z_3 = 1$)  
these forms have distinct discriminant, and this
implies that the solutions of equation \eqref{eq-sum-of-cubes-of-four-quadratic-forms}  obtained in
Theorem \ref{th-u24} span infinitely many $\op{GL}_2(\Z)$ orbits. 
\par
Note that these discriminants are not square-free. So it is possible that some of these solutions are
obtained from other ones by integral change of variables. Let us give an example to show
that this does happen sometimes.
Let $u = 2$. 
Consider the simplest solution $z = (5, 2, 1)$ of $Q_2(z) = 0$ corresponding to Ramanujan's example
given in the introduction, yielding one of the
quadratic forms $q_* = q_{6, 4, 4}$. One has $\op{disc}(q_{*} ) = -80$. 
In general, for $\alpha = (z_1 + z_3,  2 z_2,  z_1 - z_3)$ (as in Theorem \ref{th-when-u-is-2}), one has  
$\op{disc}( q_{\alpha} ) = -80 z_3^2$. So
it is possible that there is an $g \in M_2(\Z)$ with $\op{det}(g) = \pm z_3$ such that
$q_{\alpha} = q_{*}^g$. In fact one has
$q_{20, 20, 14} = q_{*}^g$ where 
$g = \bigl( \begin{smallmatrix} 2 & 1 \\ -1 & -2 \end{smallmatrix} \bigr)$ and
the solution in third row in the table above can be
obtained from Ramanujan's solution by this integer change of variable. 
\par
However it is easy to see that there are infinitely many solutions listed in Theorem \ref{th-when-u-is-2}
that are not obtainable from Ramanujan's solution or from each other in this manner. 
For example, let $z_3$ be a prime that is $1 \bmod 4$.
The equation $Q_2(z)= 0$ has a solution
\begin{equation}
z = \left( \tfrac{z_3^2 + 21}{2}, \tfrac{z_3^2 - 21}{2}, z_3 \right).
\label{eq-z-examples}
\end{equation}
In the notation of Theorem \ref{th-when-u-is-2}, this yields
\begin{equation*}
\alpha = \left(  \tfrac{z_3^2 + 2z_3 + 21}{2},  z_3^2 - 21 , \tfrac{z_3^2 - 2 z_3 + 21}{2} \right)
\text{\; and \:}
\beta = \tfrac{1}{2} \left( \tfrac{z_3^2 + 16 z_3 - 21}{2},  z_3^2 + 21 , \tfrac{z_3^2 - 16 z_3 - 21}{2} \right).
\end{equation*}
There is an easy congruence obstruction to having $q_{\alpha} = q_{*}^g$.
Let $g =  \bigl( \begin{smallmatrix} a & b \\ c & d \end{smallmatrix} \bigr) \in M_2(\Z)$.
The equality 
$q_{*}^g = q_{\alpha}$ would imply
\begin{equation*}
5 a^2 + (a + 2c)^2 = q_*( a, c) =q_{\alpha}(1, 0) =  (z_3^2 + 2 z_3 + 21)/2.
\end{equation*}
For $z_3 \equiv 1 \bmod 4$, the right hand side is equal to $12 \bmod 16$, 
while one verifies that $5 u^2 + v^2$ with $u, v \in \Z$ is never $12$ modulo $16$.
So there is no $g \in M_2(\Z)$ such that $q_*^g = q_{\alpha}$.
Also  there is not $g \in M_2(\Z)$ such that $q_*^g = q_{- \beta}$
because the coefficient of $x^2$ in $q_{\pm \beta}$ is odd if $z_3 \equiv 1 \bmod 4$ while
the coefficient of $x^2$ in $q_*^g$ is even. From this, it
 follows that the solutions stemming from the $z$'s given in equation \eqref{eq-z-examples}
cannot be obtained from Ramanujan's solution
by an integer change of variable. This includes, for example
 the solution in the above table corresponding to $z = (23, 2, 5)$.
\par
Finally, note that  if $z_3 \equiv 1 \bmod 4$, then the first component of $\beta$ is odd.
On the other hand if some odd prime $p$ divides each component of $\alpha$ then
then $p$ divides $z_3^2 + 21$ and $z_3^2 - 21$, hence divides $z_3^2$ and $21$
which is impossible because $z_3$ is a prime congruent to $1$ mod $4$.
So the only prime dividing all the components of $\alpha$ is $2$. This shows that 
 the solutions $(q_{\beta}, q_{-\alpha})$ are  primitive.
\end{remark}

\subsection*{AI use statement} This paper contains no AI generated mathematics
or AI contribution.

\end{document}